\documentclass[a4paper,11pt]{article}
\usepackage[T1]{fontenc}
\usepackage{lmodern}
\usepackage{amsmath,amssymb,amsthm}
\usepackage{hyperref}
\usepackage[capitalise,nameinlink,noabbrev]{cleveref}
\crefname{assumption}{Assumption}{Assumptions}
\crefname{conjecture}{Conjecture}{Conjectures}
\crefname{corollary}{Corollary}{Corollaries}
\crefname{lemma}{Lemma}{Lemmas}
\crefname{proposition}{Proposition}{Propositions}
\crefname{equation}{}{}
\crefname{algocf}{Algorithm}{Algorithms}
\crefname{Question}{Question}{Questions}
\newtheorem{theorem}{Theorem}
\newtheorem{example}[theorem]{Example}

\newtheorem{corollary}[theorem]{Corollary}
\newtheorem{lemma}[theorem]{Lemma}
\newtheorem{remark}[theorem]{Remark}

\AddToHook{env/lemma/begin}{\crefalias{theorem}{lemma}}
\AddToHook{env/corollary/begin}{\crefalias{theorem}{corollary}}
\usepackage[a4paper, margin=3cm]{geometry}

\usepackage{graphicx}
\usepackage{amsfonts,verbatim,cite,subcaption,tikz,float,multicol,url,booktabs,mathabx}
\usetikzlibrary{positioning,decorations.pathreplacing}
\usepackage[section]{placeins}
\usepackage[algo2e,ruled,linesnumbered]{algorithm2e}
\newcommand{\Ttran}{\mathsf{T}}
\newcommand{\e}{\mathsf{e}}
\newcommand{\tol}{\mathsf{tol}}
\newcommand{\de}{\,\mathrm{d}}
\newcommand{\fro}{\mathsf{F}}
\newcommand{\defi}{:=}
\newcommand{\van}{\mathsf{Van}}
\newcommand{\R}{\mathbb{R}}
\newcommand{\range}{\mathsf{range}}
\newcommand{\cheb}{\mathsf{Cheb}}
\newcommand{\ip}[2]{\langle #1,#2\rangle}
\newcommand{\abs}[1]{\lvert #1\rvert}

\newcommand{\gapb}{\mathsf{relgap}_b}

\renewcommand{\c}{\mathsf{c}}
\newcommand{\gapKS}{\mathsf{relgap}_{\mathrm{KS}}}
\newcommand{\gapMMM}{\mathsf{relgap}_{\mathrm{MMM}}}
\newcommand{\mv}{\mathsf{\#matvec}}
\usepackage{xcolor}
\providecommand{\spa}[1]{\mathsf{span}\{#1\}}
\providecommand{\diagM}[1]{\mathrm{diag}(#1)}
\providecommand{\abs}[1]{\lvert#1\rvert}
\providecommand{\norm}[1]{\lVert#1\rVert}
\crefname{algocf}{Algorithm}{Algorithms}

\begin{document}
\title{Sharp bounds for cluster robustness \\ of randomized small-block Lanczos methods}
\author{
    Daniel Kressner\thanks{
         Institute of Mathematics, EPF Lausanne, 1015 Lausanne, Switzerland
         (\href{mailto:daniel.kressner@epfl.ch}{daniel.kressner@epfl.ch},
         \href{mailto:nian.shao@epfl.ch}{nian.shao@epfl.ch}).
     } \and Nian Shao\footnotemark[1]
}
\maketitle

\begin{abstract}
In large-scale eigenvalue computations, block Lanczos methods often exhibit surprisingly robust convergence in the presence of tightly clustered eigenvalues, even when the block size is considerably smaller than the clusters. We provide a theoretical explanation of this phenomenon in the small-block regime by establishing a new probabilistic bound on the angle between a block Krylov subspace and a target invariant subspace. Our bound features a higher-order relative eigenvalue gap with an asymptotically optimal exponent, improving existing convergence analyses. The proof exploits moment estimates for determinants of random block Krylov matrices.
\end{abstract}



\section{Introduction}
\label{sec:intro}

There is a certain tension between the theory and practice of block Krylov subspace methods for large-scale eigenvalue problems.
On the one hand, classical convergence theory favors block sizes
commensurate with the sizes of eigenvalue clusters.
 On the other hand, the most widely used eigensolvers build on single-vector Krylov methods (that is, block size $1$), including ARPACK~\cite{Lehoucq1998} (and thus SciPy's \texttt{eigsh}~\cite{Virtanen2020}), MATLAB's \texttt{eigs}, the C++ library Spectra~\cite{Spectra}, and the default solver of SLEPc~\cite{Hernandez2005}.
For the block variants available in, for example, Trilinos/Anasazi~\cite{Baker2009} and KrylovKit.jl~\cite{KrylovKit}, block size $1$ is the default option.
Without prior information on the eigenvalue distribution, it might seem difficult to choose a suitable block size a priori, and general guidance is scarce.  A notable exception
is Parlett's observation:
\begin{quote}
 ``Researchers who have experimented with various blocksizes find the smaller sizes, such as $2$ or $3$, are most efficient.''~\cite[Sec.~13.12]{Parlett1998}
\end{quote}
In this work, we focus on (block) Lanczos methods, which specialize
Krylov subspace methods to symmetric eigenvalue problems.

\paragraph{Stagnation of single-vector Lanczos.}

\begin{figure}[htbp]
    \centering
    \includegraphics[width=\linewidth]{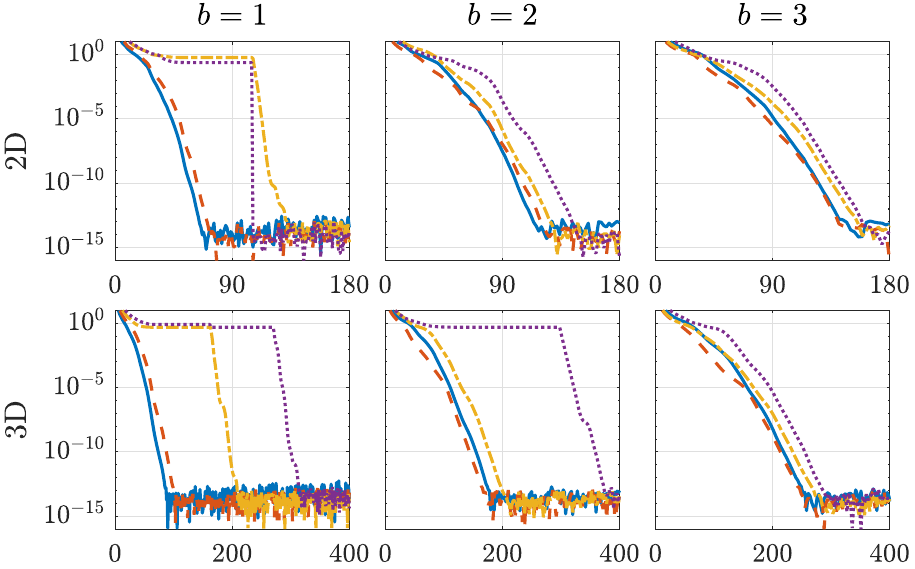}
    \caption{Block Lanczos with full reorthogonalization and a Gaussian random starting block, applied to a $20^3 \times 20^3$ finite-difference discretization of the Dirichlet Laplacian on the unit cube, for block sizes $b=1,3,10$. Each panel shows the relative errors of Ritz value approximations to the $10$ smallest eigenvalues versus $\mv$. The time shown in each panel is the wall-clock time (median of $10$ runs) needed until all ten eigenvalue approximations reach a relative error of at most $10^{-10}$.}
    \label{fig:laplace}
\end{figure}

Despite its widespread use, it is well known that the single-vector Lanczos method may encounter difficulties, such as stagnation, in the presence of multiple eigenvalues, which arise, for example, from symmetries of the
underlying physical problem.
As an illustrative example, consider a discretized Laplacian eigenvalue problem on the unit cube, whose ten smallest eigenvalues consist of a simple eigenvalue followed by three triple eigenvalues.
We aim at computing these eigenvalues with (block) Lanczos using full reorthogonalization and a Gaussian random starting block. In \cref{fig:laplace}, we report the relative errors of the Ritz values, the eigenvalue approximations returned by Lanczos, versus 
the total number of matrix-vector products, denoted by $\mv$.\footnote{Throughout this work, multiplying a matrix by a block
of $b$ vectors counts as $b$ matrix-vector products.}
As shown in the left panel of \cref{fig:laplace},
single-vector Lanczos exhibits stagnation when approximating
multiple eigenvalues. In exact arithmetic, the missing
eigenspace directions cannot be recovered from a single
starting vector; in finite precision, roundoff error
eventually introduces these directions into the computed
Krylov subspace.
In contrast, with block size $b=3$, no such stagnation is observed. While the numbers for $\mv$ remain comparable, the wall-clock time is reduced by nearly a factor of three; multiplying a matrix with a block of $b$ vectors is often significantly faster than performing $b$ individual matrix-vector products \cite[Sec.~7.7]{Bai2000}.
Setting the block size even larger, to $b=10$, still avoids stagnation, but both $\mv$ and the wall-clock time increase.

\paragraph{Small-block regime.} In the presence of tighly clustered eigenvalues, the classical concergence theory of block Lanczos~\cite{Saad1980,LiZhang2015} suggests to choose a block size not below the the size of these clusters.
For large clusters, this conservative choice can become fairly expensive. Fortunately, it turns out that much of the benefit of using a block method can already be realized with considerably smaller block sizes. In this work, we analyze the Lanczos method in such a  small-block regime. We begin by illustrating this regime with an example from null space computation.

Consider the preconditioned graph Laplacian $L$ from~\cite[Sec.~5.1]{Kressner2026}, which is a symmetric matrix of size $168\,692$ with a $122$-dimensional null space.
After splitting the zero eigenvalue into a cluster of $122$ nearby eigenvalues using a small random positive diagonal perturbation $\epsilon D$, we apply block Lanczos with full reorthogonalization and a Gaussian random starting block to compute the invariant subspace associated with the eigenvalues below $3\epsilon$ of $A = L+\epsilon D$.
As in~\cite{Kressner2026}, we choose $\epsilon=10^{-3}$ and stop the iteration as soon as $122$ Ritz values
are below $3\epsilon$.
We report the total number of matrix-vector products and the wall-clock time for block sizes $b=1,16,122$ in \cref{tab:nullspace}. While $b=1$ and $b=16$ require comparable numbers of
matrix-vector products, the computation with $b=16$ is
nearly eight times faster.
The conservative choice $b=122$ requires approximately
$60\%$ more matrix-vector products than $b=16$ and also
takes longer.
Parlett's empirical observation and the examples above point to the same phenomenon: small-block Krylov subspace methods retain the $\mv$ of single-vector Lanczos while benefiting from the efficiency of block operations. 

\begin{table}[htbp]
    \centering
    \caption{Block Lanczos with full reorthogonalization for approximating the $122$-dimensional null space of a
preconditioned graph Laplacian.}
    \label{tab:nullspace}
    \begin{tabular}{lccc}
        \toprule
        Block size $b$ & $1$ & $16$ & $122$ \\
        \midrule
        $\mv$ & 1438 & 1520 & 2440 \\
        Wall-clock time (s) & 460.3 & 58.7 & 79.5 \\
        \bottomrule
    \end{tabular}
\end{table}

\paragraph{Mathematical objective.}
Given a symmetric matrix $A\in\R^{n\times n}$, we let $\lambda_{1}\leq \dotsb\leq \lambda_{m}<\lambda_{m+1}\leq \dotsb\leq \lambda_{n}$ denote its eigenvalues. We suppose that the $m$ smallest eigenvalues are of interest and let $Q\in\R^{n\times m}$ contain the associated orthonormal eigenvectors. As explained above we aim at investigating the case when the block size $b$ is smaller than $m$. For simplicity, we assume in our analysis that \[d=m/b\] is an integer.
Meyer, Musco, and Musco~\cite{Meyer2024} used the observation
\begin{equation*}
    \mathcal K_\ell(A,\Omega)\defi \range[\Omega,A\Omega,\ldots,A^{\ell-1}\Omega] = \mathcal K_{\ell-d+1}\bigl(A,[\Omega, A\Omega, \ldots, A^{d-1}\Omega]\bigr)
\end{equation*}
to conclude that small-block Lanczos is equivalent to large-block Lanczos with nearly the same number of iterations when $\ell \gg d$, but with a highly structured starting block, a block Krylov matrix.
Applying a classical convergence bound for large-block Lanczos (see, e.g., \cite{LiZhang2015}
and \cite[Lem.~3.4]{Kressner2026}) gives the following bound in terms of subspace angles~\cite[Chap.~4, Sec.~2.1]{Stewart2001}:
\begin{equation}
    \label{eq:krylov-bound}
    \tan\angle\bigl(\range(Q),\mathcal K_\ell(A,\Omega)\bigr)\leq
    \frac{\tan\angle\bigl(\range(Q),\mathcal K_d(A,\Omega)\bigr)}{\cheb_{\ell-d}\bigl(1+2(\lambda_{m+1}-\lambda_m)/(\lambda_n-\lambda_{m+1})\bigr)},
\end{equation}
where $\cheb_{\ell-d}$ denotes the Chebyshev polynomial of the first kind of degree $\ell-d$.
The denominator in \cref{eq:krylov-bound} is well understood.
Due to rapid growth of Chebyshev polynomials outside $[-1,1]$, this denominator grows exponentially with $\ell$, at a rate determined by the relative \emph{exterior} gap $(\lambda_{m+1}-\lambda_m)/(\lambda_n-\lambda_{m+1})$. 
In contrast, the numerator $\tan\angle\bigl(\range(Q),\mathcal K_d(A,\Omega)\bigr)$ is considerably more difficult to analyze and can become very large in the presence of small eigenvalue gaps. In the extreme case, when one of the eigenvalues of interest has multiplicity larger than $b$, the numerator is infinite because the subspace $\mathcal K_\ell(A,\Omega)$ can capture at most $b$ directions of each eigenspace. This reflects the stagnation of single-vector Lanczos in \cref{fig:laplace}. On the other hand, we have seen above that convergence remains robust for modest values of $b$ in the more benign case of large clusters of distinct eigenvalues. Understanding this observed robustness requires studying the quantity $\tan\angle\bigl(\range(Q),\mathcal K_d(A,\Omega)\bigr)$ in the small-block regime. Despite recent progress
\cite{Meyer2024,Chen2026,Shao2025},
the behavior of this quantity remains considerably less
well understood than in the single-vector case ($b=1$)
analyzed in \cite{Meyer2024,Kressner2026};
see \cref{sec:comparison} for a more detailed discussion
of the literature.

\paragraph{Main contribution.}
Given a Gaussian random matrix $\Omega\in\R^{n\times b}$, we prove that the following bound holds with high probability:
\begin{equation}
    \label{eq:main}
    \tan\angle\bigl(\range(Q),\mathcal K_d(A,\Omega)\bigr) \lesssim \gapb^{-(d-1)},
\end{equation}
where $\gapb$ is the $b$th order relative eigenvalue gap defined in \cref{eq:relgapb} below. The notation $\lesssim$ hides a constant that depends on
$n$, $m$, $b$, and failure probability, but is independent of the eigenvalues of $A$.
Unlike existing analyses \cite{Meyer2024,Chen2026,Shao2025}, the asymptotics of this bound are sharp, both in its dependence on $\gapb$ and in its exponent. In particular, our result establishes and strengthens
the probabilistic bound on cluster robustness conjectured
in \cite[Sec.~3.2]{Shao2025}.
The formal result is given in \Cref{thm:main-general} below, followed by a more concrete comparison with existing results and a discussion of its implications for eigenvalue computation.  The proof is given in \cref{sec:proof}. Our analysis provides a theoretical explanation
for the favorable convergence behavior of small-block
Lanczos observed in practice, lending further support
to Parlett's empirical observation quoted above.

\paragraph{Notation.} Throughout this paper, we use $\norm{\cdot}$ to denote the spectral norm of a matrix or the Euclidean norm of a vector, whereas $\norm{\cdot}_\fro$ denotes the Frobenius norm. We use $e_{i}$ to denote the $i$th canonical basis vector.
\section{Cluster robustness of Randomized Small-Block Lanczos (RSBL)}
\label{sec:theory}

This section states our main theoretical result~\cref{eq:main}
in detail, compares it with existing results, and discusses
its implications for the convergence of RSBL.

\subsection{Main theorem}

Given a symmetric matrix $A\in\R^{n\times n}$, consider the spectral decomposition
\begin{equation} \label{eq:spectraldecomp}
  A = \begin{bmatrix} Q & Q_{\perp} \end{bmatrix}
      \begin{bmatrix} \Lambda & \\ & \Lambda_{\perp} \end{bmatrix}
      \begin{bmatrix} Q & Q_{\perp} \end{bmatrix}^{\Ttran}.
\end{equation}
Here, $\Lambda=\operatorname{diag}(\lambda_1,\dots,\lambda_m)$ contains the eigenvalues $\lambda_1\le\cdots\le\lambda_m$ of interest,
where $m=bd$ for integers $b$ and $d$.\footnote{For $m$ not a multiple of $b$, one can replace
$m$ with $b\cdot \lceil m/b\rceil$, provided that the enlarged
target spectrum satisfies the assumptions of our analysis;
see also \cite[Lem.~3.5]{Chen2026}.}
We assume that they are separated from the rest of the spectrum, that is, none of the eigenvalues in $\Lambda_\perp = \operatorname{diag}(\lambda_{m+1},\dotsc,\lambda_n)$ is contained in $[\lambda_1,\lambda_m]$. 
The orthogonal matrix $[Q,Q_{\perp}]$ contains the eigenvectors of $A$, partitioned in accordance with $\Lambda, \Lambda_\perp$.
Note that we do not (yet) assume that the eigenvalues of interest are the smallest ones; this will only be assumed later on, in \Cref{sec:convrsbl}, when we apply our result to the convergence of RSBL.

\begin{figure}[htbp]
  \centering
  \begin{tikzpicture}[x=1.1cm, >=stealth]
    \draw[->] (-0.5,0) -- (10,0);
    \foreach \x/\lab in {0/1, 0.45/2, 0.9/3, 3.5/4, 4.3/5, 5.1/6}{
      \fill[blue] (\x,0) circle (2.2pt);
      \node[below=3pt, font=\scriptsize] at (\x,0) {$\lambda_{\lab}$};
    }
    \foreach \x in {7, 8, 9.2}{
      \draw[thick] (\x,0) circle (2.2pt);
    }
    \node[below=3pt, font=\scriptsize] at (7,0) {$\lambda_{7}$};
    \node[below=3pt, font=\scriptsize] at (8.1,0) {$\cdots$};
    \node[below=3pt, font=\scriptsize] at (9.2,0) {$\lambda_{n}$};
    \draw[<->, red] (0,-0.75) -- (0.45,-0.75);
    \node[below, red, font=\scriptsize, align=center] at (0.225,-0.8) {classical gap\\ $\lambda_2-\lambda_1$};
    \draw[<->, blue] (0,0.45) -- (3.5,0.45);
    \node[above, blue, font=\scriptsize] at (1.75,0.45) {third order gap $\lambda_{4}-\lambda_1$};
  \end{tikzpicture}
  \caption{Eigenvalues of interest $\lambda_1,\ldots,\lambda_6$ (filled) forming clusters of size $3$, and remaining eigenvalues (open). The classical gap $\min_{1\le i\le 5}(\lambda_{i+1}-\lambda_i)$ is determined by eigenvalue gaps within the cluster and is small, whereas the third-order gap $\min_{1\leq i\leq3}(\lambda_{i+3}-\lambda_i)$ is determined by the larger separation between the clusters.}
  \label{fig:gaps}
\end{figure}
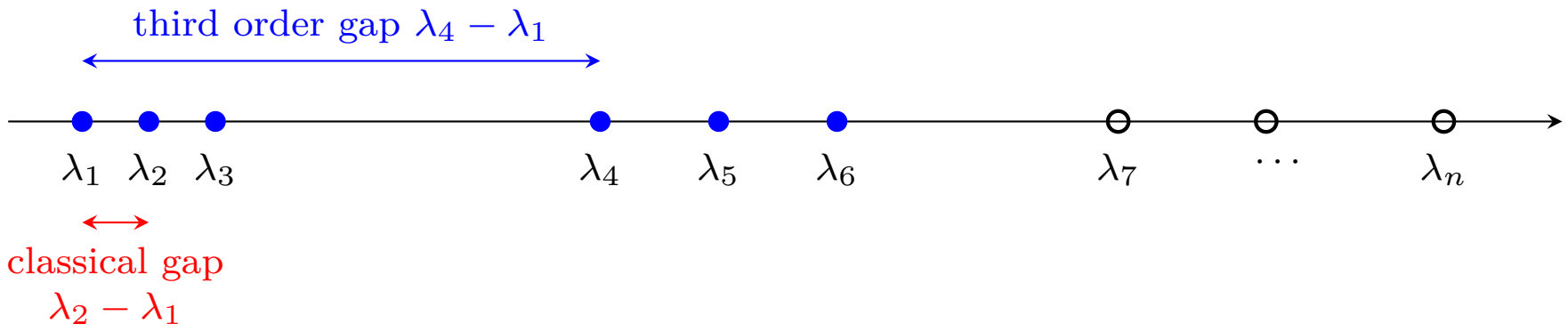

Intuitively, when using block size $b$, cluster robustness should depend on the $b$th-order gaps $\lambda_{i+b}-\lambda_i$ for $i =1,\ldots, m-b$ rather than the classical gap; see \cref{fig:gaps}.
For our analysis, we define the $b$th-order \emph{relative} gap
\begin{equation}
  \label{eq:relgapb}
\gapb \defi \min_{1\le i\le m-b}\ \min_{m<j\leq n} \frac{\lambda_{i+b}-\lambda_i}{\max\{\abs{\lambda_i-\lambda_j},\abs{\lambda_{i+b}-\lambda_j}\}}.
\end{equation}

We are now ready to state the main result of this paper.
\begin{theorem}
  \label{thm:main-general}
Consider a symmetric matrix $A\in\R^{n\times n}$ with the
spectral decomposition~\cref{eq:spectraldecomp}, where
$m=bd<n$ for integers $b\geq1$ and $d\geq2$.
Assume that $\lambda_1\leq\cdots\leq\lambda_m$,
that $\lambda_j\notin[\lambda_1,\lambda_m]$ for $j \ge m+1$,
and that $\gapb>0$.
  For any $0<\delta<1$ and $0<\tau\leq1$, define 
  \begin{align*}
    \chi_{b,d}
    &\defi
    \begin{cases}
      1, & b=1,\\
      \displaystyle 4^{d-1}
      \sum_{h=0}^{\min\{b-1,d-1\}}
      (b-1)\binom{d}{h}\binom{d-1}{h}, & b\geq2,
    \end{cases}\\
    \chi_\tau
    &\defi
    \biggl(\frac{\Gamma\bigl((2+\tau)/(2\tau)\bigr)}{\sqrt\pi}\biggr)^{\tau/2}
    \biggl(\frac{\Gamma\bigl(\tau/(4+2\tau)\bigr)}{\sqrt\pi}\biggr)^{1+\tau/2},\\
    \chi_{b,d,n,\delta,\tau}
    &\defi
    \frac{\chi_\tau^m\sqrt{m(n-m)\chi_{b,d}}}{\delta^{1+\tau}}.
  \end{align*}
  Let $\Omega\in\R^{n\times b}$ be a Gaussian random matrix. Then the inequality
  \begin{equation*}
  \tan\angle\bigl(\range(Q),\mathcal K_d(A,\Omega)\bigr)
  \leq \chi_{b,d,n,\delta,\tau}\,\gapb^{-(d-1)}
  \end{equation*}
  holds with probability at least $1-\delta$.
\end{theorem}

The prefactor $\chi_{b,d,n,\delta,\tau}$ grows exponentially with $m$.
For $\tau=1$, it involves the factors $\chi_1^m \approx 3.94^m$ and $\delta^{-2}$. Smaller values
of $\tau$ allow for a dependence on $\delta$ arbitrarily
close to $\delta^{-1}$, at the expense of an even larger constant.
While these constants are likely far from optimal, the following example shows that the
exponent $d-1$ of $1/\gapb$ cannot be improved in general.

\begin{example}
  \label{ex:sharpness}
  For $0<\alpha\leq1$, consider a matrix $A$ in spectral decomposition~\cref{eq:spectraldecomp} with
  \begin{equation*}
    \Lambda=\begin{bmatrix}
      \alpha I_b & & & \\
      & 2\alpha I_b & & \\
      & & \ddots & \\
      & & & d\alpha I_b
    \end{bmatrix}
    \quad\text{and}\quad
    \Lambda_\perp=-I_{n-m}.
  \end{equation*}
  Then $\lambda_{i+b}-\lambda_i=\alpha$ for 
$i=1,\ldots,m-b$, and hence
  \begin{equation*}
    \gapb=\frac{\alpha}{1+d\alpha}\geq\frac{\alpha}{1+d}.
  \end{equation*}
  Let $\Omega_1\in\R^{b\times b}$ contain the first $b$ rows of $Q^{\Ttran}\Omega$, and consider the degree-$(d-1)$ polynomial
  \begin{equation*}
    f(t)=\prod_{k=2}^{d}\frac{t-k\alpha}{\alpha-k\alpha},
  \end{equation*}
  satisfying $f(\alpha)=1$ and $f(j\alpha)=0$ for $j=2,\dotsc,d$.
  For $y\in\R^b$, the vector $x=f(A)\,\Omega\,\Omega_1^{-1}y$ belongs to $\mathcal K_d(A,\Omega)$ and satisfies
  \begin{align*}
    Q^{\Ttran}x&=f(\Lambda)\,Q^{\Ttran}\Omega\,\Omega_1^{-1}y=\begin{bmatrix} y\\ 0\end{bmatrix},\\
    Q_\perp^{\Ttran}x&=f(\Lambda_\perp)\,Q_\perp^{\Ttran}\Omega\,\Omega_1^{-1}y=f(-1)\,Q_\perp^{\Ttran}\Omega\,\Omega_1^{-1}y.
  \end{align*}
  Moreover,
  \begin{equation*}
    \abs{f(-1)}=\prod_{k=2}^{d}\frac{1+k\alpha}{(k-1)\alpha}\geq\frac{\alpha^{-(d-1)}}{(d-1)!}\geq\frac{\gapb^{-(d-1)}}{(d+1)^{d-1}(d-1)!}.
  \end{equation*}
  Therefore, using $\norm{Q_\perp^{\Ttran}\Omega}\leq\norm{Q_\perp^{\Ttran}\Omega\,\Omega_1^{-1}}\,\norm{\Omega_1}$, we obtain
  \begin{align*}
    \tan\angle\bigl(\range(Q),\mathcal K_d(A,\Omega)\bigr)
    &\geq\max_{y\neq0}\frac{\norm{Q_\perp^{\Ttran}x}}{\norm{Q^{\Ttran}x}}
    =\abs{f(-1)}\,\norm{Q_\perp^{\Ttran}\Omega\,\Omega_1^{-1}}\\
    &\geq\frac{\norm{Q_\perp^{\Ttran}\Omega}}{(d+1)^{d-1}(d-1)!\,\norm{\Omega_1}}\,\gapb^{-(d-1)}.
  \end{align*}
  As the random factor $\norm{Q_\perp^{\Ttran}\Omega}/\norm{\Omega_1}$ does not depend on $\alpha$, this lower bound grows at least like $\gapb^{-(d-1)}$ as $\alpha\to0$, matching the upper bound of \cref{thm:main-general}.
\end{example}

\begin{figure}[t]
    \centering
    \includegraphics[width=0.9\linewidth]{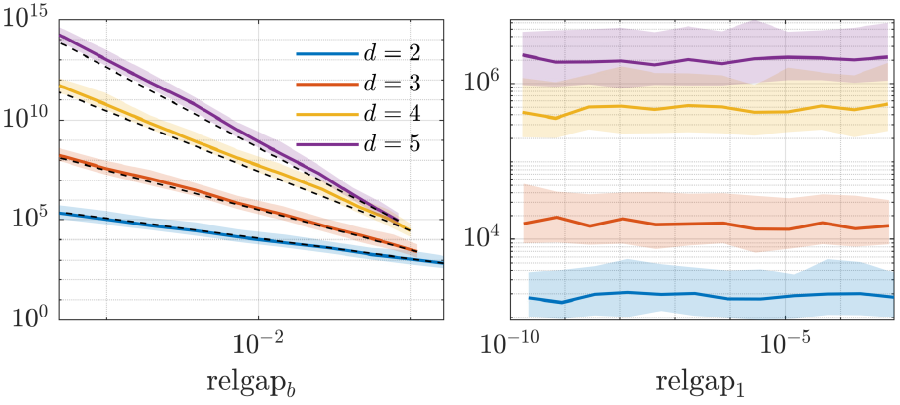}
    \caption{Median (solid) and quartiles (shaded) of $\tan\angle\bigl(\range(Q),\mathcal K_d(A,\Omega)\bigr)$ over $200$ trials. Left: versus $\gapb$, with dashed reference lines proportional to $\gapb^{-(d-1)}$. Right: versus $\mathsf{relgap}_1$ with $\gapb$ nearly fixed.}
    \label{fig:sharpness}
\end{figure}

Let us also illustrate numerically that the gap $\gapb$ and its exponent $d-1$ in \cref{thm:main-general} may remain sharp for more general spectra.
The setting is similar to that of \cite{Shao2025}.
Since Gaussian random matrices are invariant under orthogonal transformations, we may assume that $A$ is diagonal. We choose $n=1000$ and $b=3$.
For $d=2,3,4,5$, the $m=bd$ eigenvalues of interest are split into clusters of sizes at most $b$, namely
$(3,1,2)$, $(3,1,1,1,3)$, $(1,3,3,1,1,3)$, and $(2,2,1,2,1,3,2,2)$, respectively.
The $j$th cluster consists of eigenvalues uniformly spaced in $[j\alpha,j\alpha+\beta]$, so $\alpha$ controls the distance between neighboring clusters and $\beta$ the distances within each cluster. The remaining eigenvalues are uniformly spaced in $[-2,-1]$. \Cref{fig:sharpness} reports the median and the quartiles of the cluster robustness measure $\tan\angle\bigl(\range(Q),\mathcal K_d(A,\Omega)\bigr)$ over $200$ Gaussian random matrices $\Omega$.
In the left panel, $\alpha=2^{-1},\ldots,2^{-10}$ and $\beta=10^{-6}$; this quantity exhibits the
predicted growth proportional to $\gapb^{-(d-1)}$.
Note that the exponent is determined by $d=m/b$ rather than by the number of clusters; for example, there are $8$ clusters for $d=5$.
In the right panel, $\alpha=2^{-3}$ and $\beta=2^{-8},\ldots,2^{-30}$; cluster robustness does not seem to depend on the classical relative gap $\mathsf{relgap}_1$, which coincides with $\gapb$ for $b=1$.

\subsection{Comparison with existing results}
\label{sec:comparison}

We compare \cref{thm:main-general} with existing estimates
of cluster robustness for RSBL. For the estimates from
\cite{Kressner2026,Chen2026}, we use the classical relative gap
\begin{equation*}
    \gapKS\defi\min_{1\leq i\leq m-1}
    \frac{\lambda_{i+1}-\lambda_i}{\lambda_{\max}(A)-\lambda_{\min}(A)}.
\end{equation*}
We note that $\gapKS\leq\gapb$.
For $b>1$, the difference can be substantial in the
presence of tightly clustered eigenvalues. While
$\gapKS$ becomes small when any two eigenvalues of
interest approach each other, $\gapb$ remains bounded
away from zero as long as no clusters of size larger than $b$ coalesce.

For positive semidefinite $A$ whose eigenvalues of interest
are the $m$ largest ones, we are in the setting considered in \cite{Meyer2024},
which essentially uses a $b$th-order relative gap of the form 
\[
    \gapMMM \defi
    \min_{1\leq i\leq m-b}
    \frac{\lambda_{i+b}-\lambda_i}{\lambda_{i+b}}.
\]
Our $\gapb$ is never smaller than $\gapMMM$ because of $0\leq\lambda_j\leq\lambda_1$ for $j>m$. The two gaps coincide when $A$ is singular, but $\gapb$ is intrinsically invariant under shifts of $A$.
Moreover, $\gapb$ also applies to indefinite matrices and interior eigenvalues.

\paragraph{Comparison for $b=1$}
This situation is fairly well understood. Assuming that the eigenvalues of interest are the
$m=d$ smallest eigenvalues of $A$, we have, by
\cite[Thm.~3.1]{Kressner2026},
\begin{equation} \label{eq:ksbound}
    \tan\angle\bigl(\range(Q),\mathcal K_d(A,\Omega)\bigr)
    \leq
    \frac{\sqrt{2}\,d\sqrt{5\pi(n-d)\log(2n/\delta)}}
         {\delta(d-1)!}
    \Bigl(\frac{2}{\gapKS}\Bigr)^{d-1}.
\end{equation}
with probability at least $1-\delta$.
Both this bound and our bound from \cref{thm:main-general} feature the same gap exponent $d-1$.
However, owing to the term $(d-1)!$ in the denominator and the milder dependence on $\delta$, the bound~\eqref{eq:ksbound} features a more favorable prefactor, especially when $d$ grows.

\paragraph{Comparison for $b>1$}

Two existing analyses~\cite{Meyer2024,Chen2026} for cluster robustness of RSBL with $b>1$ are particularly relevant to this work.
To focus on the essential distinction, we translate these estimates into our notation and suppress gap-independent factors.
Adapting the proof of \cite[Thm.~4.4]{Meyer2024} to use powers of $A$ rather than $A A^\top = A^2$ gives
\begin{equation} \label{eq:result1}
     \tan\angle\bigl(\range(Q),\mathcal K_{m-b+1}(A,\Omega)\bigr)
    \lesssim \gapMMM^{-(m-b)}.
\end{equation}
While this bound features a favorable $b$th-order gap,
it has two limitations.
First, it applies to a Krylov subspace generated by
$m-b+1$ rather than $d=m/b$ block steps, corresponding
to $(m-b)(b-1)$ additional $\mv$.
Second, and more importantly, its gap exponent
$m-b=b(d-1)$ is larger by a factor of $b$.

A more recent estimate in \cite[Thm.~4.1]{Chen2026} gives
\begin{equation} \label{eq:result2}
    \tan\angle\bigl(\range(Q),\mathcal K_d(A,\Omega)\bigr)
    \lesssim\gapKS^{-6(d-1)}.
\end{equation}
This result uses only $d$ block Krylov steps and has an
exponent proportional to $d-1$, but its dependence on
the classical gap means that the bound degenerates when the target eigenvalues
are clustered.

Our result in \cref{thm:main-general} combines the
favorable $b$th-order gap dependence of~\eqref{eq:result1} 
with an exponent proportional to $d-1$, as in~\eqref{eq:result2}, improving this exponent to the
optimal value $d-1$.
On the other hand, the gap-independent constant in
the bound of \cite{Chen2026} is more favorable.

\subsection{Convergence of RSBL} \label{sec:convrsbl}

We now use \cref{thm:main-general} to derive convergence guarantees for RSBL applied to computing the smallest $m$ eigenvalues among the eigenvalues
\begin{equation*}
  \lambda_{1}\leq \dotsb\leq \lambda_{m}<\lambda_{m+1}\leq \dotsb\leq \lambda_{n}.
\end{equation*}
of a symmetric matrix $A$; see \cref{alg:rsbl-eigenvalues} for the pseudocode.
\begin{algorithm2e}[htbp]
  \caption{RSBL for smallest eigenvalues of symmetric matrix}
  \label{alg:rsbl-eigenvalues}
  \KwIn{A symmetric matrix $A\in\R^{n\times n}$, block size $b$, number of target eigenvalues $m=bd<n$, and number of block steps $\ell\geq d$.}
  Draw a Gaussian random matrix $\Omega\in\R^{n\times b}$\;
  Compute an orthonormal basis $V$ of
$\mathcal K_\ell(A,\Omega)$ using block Lanczos\;
Compute the $m$ smallest eigenpairs $(\theta_i,y_i)$
of $V^{\Ttran}AV$\;
  \Return the Ritz pairs $(\theta_i,Vy_{i})$ for $i=1,\dotsc,m$\;
\end{algorithm2e}

When the $m$ smallest eigenvalues are targeted, the quantity $\gapb$ defined in \cref{eq:relgapb} becomes
\begin{equation*}
  \gapb=\min_{1\leq i\leq m-b}
      \frac{\lambda_{i+b}-\lambda_i}{\lambda_n-\lambda_i}.
\end{equation*}
Plugging \cref{thm:main-general} into the convergence bound~\cref{eq:krylov-bound} gives the following result.

\begin{corollary}
  \label{cor:extreme-eigenvalues}
  Assume that $\gapb>0$, $m=bd<n$, and $\lambda_n>\lambda_{m+1}$. Let $\Omega\in\R^{n\times b}$ be a Gaussian random matrix, let $0<\delta<1$ and $0<\tau\leq1$, and let $\chi_{b,d,n,\delta,\tau}$ be as in \cref{thm:main-general}. Then, with probability at least $1-\delta$,
the following bound holds simultaneously for every
$\ell\geq d$:
  \begin{equation*}
      \tan\angle\bigl(\range(Q),\mathcal K_\ell(A,\Omega)\bigr)
      \leq
      \frac{\chi_{b,d,n,\delta,\tau}\gapb^{-(d-1)}}
      {\cheb_{\ell-d}\bigl(1+2(\lambda_{m+1}-\lambda_m)/(\lambda_n-\lambda_{m+1})\bigr)},
  \end{equation*}
  where $Q$ contains (orthonormal) eigenvectors associated with $\lambda_1,\dotsc,\lambda_m$, and $\cheb_{\ell-d}$ is the Chebyshev polynomial of the first kind of degree $\ell-d$.
\end{corollary}
Combined with standard error bounds for the
Rayleigh--Ritz procedure \cite[Chap.~11]{Parlett1998}, \cref{cor:extreme-eigenvalues} implies convergence results for the Ritz values and the approximate invariant subspace computed by RSBL.

Combining \cref{cor:extreme-eigenvalues} with the growth of
Chebyshev polynomials \cite[Chap.~12]{Parlett1998}, we obtain
that the number of matrix-vector products sufficient to achieve
$\tan\angle\bigl(\range(Q),\mathcal K_\ell(A,\Omega)\bigr)
\leq\tol$ satisfies
\begin{equation*}
  \mv = \mathcal O\Bigl(
    \left(
      m\log(\gapb^{-1}) + bm
      + b\log\frac{n}{\delta\cdot \tol}
    \right)
    \Bigl(\frac{\lambda_n-\lambda_m}
               {\lambda_{m+1}-\lambda_m}\Bigr)^{1/2}
  \Bigr)
\end{equation*}
with probability at least $1-\delta$,
where the hidden constant only depends on $\tau$.
In particular, the coefficient of $\log(\gapb^{-1})$
does not grow with the block size $b$.
This reflects what we have observed above; in the small-block regime the number
of matrix-vector products seems to depend only mildly on $b$.
More importantly, $\gapb$ can be considerably larger than
the classical relative gap, potentially resulting in a substantially
improved convergence bound.
Combined with the computational efficiency of block
operations, this provides theoretical evidence for the favorable
performance of small-block Lanczos in practice.

\begin{remark}
  Plugging \cref{thm:main-general} into~\cite[Thm.~3.1]{Meyer2024} gives a similar complexity bound for low-rank approximation.
  Compared with \cite{Chen2026}, this yields an estimate
with a more favorable dependence on the eigenvalue gaps,
at the expense of less favorable constants.
\end{remark}

\color{black}
\section{Proof of the main result}
\label{sec:proof}

In this section, we will derive the result of \cref{thm:main-general}, which bounds the angle between $\range(Q)$ and $\mathcal K_d(A,\Omega)$. By the orthogonal invariance of Gaussian random matrices, we may assume
without loss of generality that $A$ is diagonal,
\begin{equation*}
    A = \begin{bmatrix} \Lambda & \\ & \Lambda_{\perp} \end{bmatrix}
        = \operatorname{diag}(\lambda_1,\dots,\lambda_m,\lambda_{m+1},\dots,\lambda_n),
\end{equation*}
and $Q=\big[ e_1,\dots,e_m \big]$. 
By partitioning 
$
\Omega = \begin{bmatrix} G \\ G_{\perp}\end{bmatrix}
$
accordingly, the block Krylov matrix can be written as
\begin{equation} \label{eq:krylovpart}
    [\Omega, A\Omega,\dots,A^{d-1}\Omega]
    =\begin{bmatrix}
        G & \Lambda G & \cdots & \Lambda^{d-1}G\\
        G_{\perp} & \Lambda_{\perp}G_{\perp} & \cdots & \Lambda_{\perp}^{d-1}G_{\perp}
    \end{bmatrix}
    =:\begin{bmatrix}K\\ K_{\perp}\end{bmatrix},
\end{equation}
where $K\in\R^{m\times m}$ and $K_\perp\in\R^{(n-m)\times m}$ are again block Krylov matrices. 
\cref{cor:var} below shows that 
$\mathbb E\abs{\det K}^2>0$, provided that $\gapb>0$. Because $\det K$ is polynomial in the entries of $G$, this implies that $K$ is nonsingular almost surely.
Using an expression for the tangent of subspace angles from~\cite[p.~232]{StewartSun1990}, we obtain
\begin{equation}
\tan\angle\bigl(\spa{e_{1},\dotsc,e_{m}},\mathcal K_d(A,\Omega)\bigr)=\|K_{\perp}K^{-1}\| = \frac{\norm{M}}{\abs{\det K}}
    \leq\frac{\norm{M}_{\fro}}{\abs{\det K}},
    \label{eq:Kperp-Kinv-cramer}
\end{equation}
with $M:=K_{\perp}K^{-1}\det K$. 

The proof of Theorem~\ref{thm:main-general} proceeds
by controlling the denominator in~\cref{eq:Kperp-Kinv-cramer} through 
the negative moments of $\abs{\det K}$ and the numerator in~\cref{eq:Kperp-Kinv-cramer}
through the positive moments of $\norm{M}_{\fro}$. The following two theorems provide such moment bounds; their proofs are deferred to \cref{sec:negmoments,sec:proof-high-moment}, respectively. The statements and proofs of these results
will make use of negative and positive moments of a standard normal random variable $\gamma \sim \mathcal N(0,1)$:
\begin{equation}
        \mu_s := \mathbb E\abs{\gamma}^{s}
        =\sqrt{2/\pi}\int_0^\infty x^{s}\e^{-x^2/2}\de x
        =2^{s/2} \pi^{-1/2} \Gamma\bigl((s+1)/2\bigr), \quad s > -1,
\end{equation}
where $\Gamma(\cdot)$ denotes the Gamma function.

\begin{theorem}
    \label{thm:detK-negative-moment}
    Suppose that $\gapb>0$. Then, for any $0<q<1$, the block Krylov matrix $K$ defined in~\cref{eq:krylovpart} satisfies
    \begin{equation*}
        \bigl(\mathbb E\abs{\det K}^{-q}\bigr)^{1/q}
        \leq \mu_{-q}^{m/q}\,
        \bigl(\mathbb E\abs{\det K}^2\bigr)^{-1/2}.
    \end{equation*}
\end{theorem}

\begin{theorem}
    \label{thm:M-high-moment}
    Suppose that $\gapb>0$. Then, for every $p\geq2$,
    \begin{equation*}
        \bigl(\mathbb E\norm{M}_\fro^p\bigr)^{1/p}
        \leq\mu_p^{m/p} \sqrt{m(n-m)\chi_{b,d}}\,(\gapb)^{-(d-1)}
        \bigl(\mathbb E\abs{\det K}^2\bigr)^{1/2},
    \end{equation*}
    where $\chi_{b,d}$ is defined in \cref{thm:main-general}.
\end{theorem}

\begin{proof}[Proof of \cref{thm:main-general}]
The proof combines the results of \cref{thm:detK-negative-moment,thm:M-high-moment} through the generalized Hölder inequality
for nonnegative random variables $X,Y$:
\begin{equation}
    \label{eq:generalized-holder}
    \bigl(\mathbb E(XY)^r\bigr)^{1/r}\leq\bigl(\mathbb EX^p\bigr)^{1/p}\bigl(\mathbb EY^q\bigr)^{1/q}
    \quad\text{for} \quad p,q,r>0 \text{ satisfying } \frac1r=\frac1p+\frac1q.
\end{equation}
For fixed $0<\tau\leq1$ we apply \cref{eq:generalized-holder} with
\begin{equation*}
    X=\norm{M}_\fro,\quad Y=\abs{\det K}^{-1},\quad
    r=\frac{1}{1+\tau},\quad p=\frac{2}{\tau},\quad q=\frac{2}{2+\tau}.
\end{equation*}
These choices satisfy $1/p+1/q=\tau/2+1+\tau/2=1/r$.
Since $p\geq2$, \cref{thm:M-high-moment} gives
\begin{equation*}
    \bigl(\mathbb E\norm{M}_\fro^{p}\bigr)^{1/p}
    \leq 2^{m/2}\biggl(\frac{\Gamma\bigl((2+\tau)/(2\tau)\bigr)}{\sqrt\pi}\biggr)^{m\tau/2}\sqrt{m(n-m)\chi_{b,d}}\,(\gapb)^{-(d-1)}\bigl(\mathbb E\abs{\det K}^2\bigr)^{1/2}.
\end{equation*}
Since $0<q<1$, \cref{thm:detK-negative-moment} gives
\begin{equation*}
    \bigl(\mathbb E\abs{\det K}^{-q}\bigr)^{1/q}
    \leq\frac{1}{2^{m/2}}\biggl(\frac{\Gamma\bigl(\tau/(4+2\tau)\bigr)}{\sqrt\pi}\biggr)^{m(1+\tau/2)}\bigl(\mathbb E\abs{\det K}^2\bigr)^{-1/2}.
\end{equation*}
Multiplying these two bounds, the second moment of $\det K$ cancels, and the definitions of $\chi_\tau$ and $\chi_{b,d,n,\delta,\tau}$ in \cref{thm:main-general} yield
\begin{equation*}
    \begin{aligned}
        \mathbb E\Bigl(\frac{\norm{M}_\fro}{\abs{\det K}}\Bigr)^{1/(1+\tau)}
    &\leq\bigl(\chi_\tau^m\sqrt{m(n-m)\chi_{b,d}}\,(\gapb)^{-(d-1)}\bigr)^{1/(1+\tau)}\\
    &=\delta\,\bigl(\chi_{b,d,n,\delta,\tau}\,(\gapb)^{-(d-1)}\bigr)^{1/(1+\tau)}.
    \end{aligned}
\end{equation*}
By Markov's inequality, we therefore obtain with probability at least $1-\delta$ that
\begin{equation*}
    \frac{\norm{M}_\fro}{\abs{\det K}}\leq\chi_{b,d,n,\delta,\tau}\,(\gapb)^{-(d-1)}.
\end{equation*}
On this event, \cref{eq:Kperp-Kinv-cramer} implies
\begin{equation*}
  \tan\angle\bigl(\spa{e_1,\dots,e_m},\mathcal K_d(A,\Omega)\bigr)
  =\|K_\perp K^{-1}\|\leq\chi_{b,d,n,\delta,\tau}\,(\gapb)^{-(d-1)}.
\end{equation*}
\end{proof}

\subsection{Negative moments of $\abs{\det K}$ (Proof of \cref{thm:detK-negative-moment})} \label{sec:negmoments}

To prove \cref{thm:detK-negative-moment}, we will derive a determinant formula that explicitly expresses $\det K$ as a multilinear form of Gaussian random vectors. For this purpose, we derive a representation of $K$ involving 
\begin{equation*}
    \van = \begin{bmatrix}
    1 & \lambda_1 & \lambda_1^2 & \cdots & \lambda_1^{d-1} \\
    1 & \lambda_2 & \lambda_2^2 & \cdots & \lambda_2^{d-1} \\
    \vdots & \vdots & \vdots & \ddots & \vdots \\
    1 & \lambda_m & \lambda_m^2 & \cdots & \lambda_m^{d-1}
    \end{bmatrix} \in \R^{m\times d},
\end{equation*}
the Vandermonde matrix associated with the eigenvalues $\lambda_1 \le \cdots \le \lambda_m$ of $A$. For a suitable permutation matrix $\Pi$, permuting the columns of $K$ gives the Vandermonde-like matrix
\begin{equation*}
    K\Pi = \begin{bmatrix}
        \diagM{g_{1}}\van & \diagM{g_{2}}\van & \cdots & \diagM{g_{b}}\van
    \end{bmatrix},
\end{equation*}
where $g_{k}=[g_{1,k},\dots,g_{m,k}]^{\Ttran}\in\R^{m}$ denotes the $k$th column of $G$ and we recall that $m=bd$.

To expand the determinant of $K\Pi$, we first 
introduce some combinatorial notation. Consider a coloring function $\phi:\{1,\dots,m\}\to\{1,\dots,b\}$, which assigns a color to each of the $m$ rows of $K\Pi$. The color class of $k \in \{1,\ldots,b\}$ is given by 
\[
S_{\phi,k}\defi \phi^{-1}(k) \subset \{1,\dots,m\},
\]
and the coloring is \emph{balanced} when the cardinality of each color class satisfies $|S_{\phi,k}|=d$.
Given $\phi$, we will select the rows $S_{\phi,k}$ from the $k$th block column of $K\Pi$
and the balancedness condition ensures that this selection is a square $d\times d$ submatrix.

For an arbitrary finite index set $S\subset\{1,\dotsc,n\}$, we define the Vandermonde determinant
\begin{equation*}
\Delta(S)\;\defi\;\prod_{i<k\,,\;i,k\in S}(\lambda_k-\lambda_i).
\end{equation*}

The following determinant expansion can be found in~\cite[Lemma 3.8]{RiderValko2026}; we include a short proof for completeness.
\begin{lemma} \label{lemma:detphik}
With the notation introduced above, the determinant of the Vandermonde-like matrix $K\Pi$ is given by
    \begin{equation*}
        \det(K\Pi) = \sum_{\phi\in\Phi_{\mathsf{bal}}} s_{\phi}\cdot \Delta_{\phi} \cdot g_{\phi},
    \end{equation*}
for some signs $s_{\phi}=\pm 1$, where 
$\Phi_{\mathsf{bal}}$ denotes the set of balanced colorings, and
    \begin{equation*}
\Delta_{\phi}\;\defi\;\prod_{k=1}^b\Delta(S_{\phi,k}),
\qquad 
g_{\phi}\;\defi\;\prod_{k=1}^m g_{k,\phi(k)}.
\end{equation*}
\end{lemma}
\begin{proof}
Partition $K\Pi$ into the $b$ block columns $B_k = \diagM{g_k}\cdot \van$ for $k = 1,\ldots,b$. Applying the Laplace expansion successively to these block columns, we can write
\begin{align*}
\det(K\Pi)
&= \sum_{\phi\in\Phi_{\mathsf{bal}}} s_\phi
   \prod_{k=1}^b \det\bigl(B_k(S_{\phi,k},:)\bigr) \\
&= \sum_{\phi\in\Phi_{\mathsf{bal}}} s_\phi
   \prod_{k=1}^b \Big[
     \Bigl(\prod_{i\in S_{\phi,k}} g_{i,k}\Bigr)
     \det\bigl(\van(S_{\phi,k},:)\bigr)
   \Big] 
= \sum_{\phi\in\Phi_{\mathsf{bal}}} s_\phi\, g_\phi\, \Delta_\phi,
\end{align*}
where the last equality uses 
$\det\bigl(\van(S_{\phi,k},:)\bigr) = \Delta(S_{\phi,k})$ and the fact that each row $i$ belongs to exactly one class, namely $S_{\phi,\phi(i)}$.
\end{proof}

The following corollary establishes the result of \cref{thm:detK-negative-moment}.
\begin{corollary}
    \label{cor:var}
    If $\gapb>0$, then $\mathbb{E}\abs{\det K}^{2}>0$ and
    \begin{equation} \label{eq:s}
        \bigl(\mathbb E\abs{\det K}^{-q}\bigr)^{1/q}
        \leq \mu_{-q}^{m/q}\,
        \bigl(\mathbb E\abs{\det K}^2\bigr)^{-1/2}
    \end{equation}
    for any $0 < q < 1$.
\end{corollary}
\begin{proof}
For $i=1,\ldots,n$, let $z_i\in\R^b$ denote the
transpose of the $i$th row of $\Omega$.
These are independent standard Gaussian random vectors.
\Cref{lemma:detphik} allows us to rewrite
\begin{equation} \label{eq:innerprod} 
  \det(K\Pi)
  =
  \langle
    u,
    z_1\otimes\cdots\otimes z_m
  \rangle, \qquad u:= \sum_{\phi\in\Phi_{\mathsf{bal}}}
      s_\phi \Delta_\phi\,
      e_{\phi(1)}\otimes\cdots\otimes e_{\phi(m)}.
\end{equation}
Using \Cref{lemma:moments} with $s = 2$, it follows that \[
\mathbb{E}\abs{\det K}^{2} = \|u\|^2 = \sum_{\phi\in\Phi_{\mathsf{bal}}} \Delta_\phi^2 
                                                         \]
    When $\gapb>0$, we have
    \begin{equation*}
        \lambda_{i}<\lambda_{i+b}<\dotsb<\lambda_{i+(d-1)b}\quad\text{for all}\quad i=1,\dotsc,b.     
    \end{equation*}
    For the balanced coloring $\phi_{0}$ defined by
    $
        \phi_{0}(j) = \bigl((j-1)\bmod b\bigr) + 1,  
    $
    we have $\Delta_{\phi_{0}}>0$ and, consequently, 
    $\mathbb{E}\abs{\det K}^{2}>0$. 
    
    Finally, the inequality~\cref{eq:s} is established by another application of \Cref{lemma:moments}, now with $s = -q$, to~\cref{eq:innerprod}.
\end{proof}

\subsection{Positive moments of $\norm{M}_{\fro}$ (Proof of \cref{thm:M-high-moment})}
\label{sec:proof-high-moment}

Let \(K^{(i\leftarrow j)}\) denote the matrix obtained by replacing
row \(i\) of \(K\) with row \(j\) of \(K_\perp\). 
Using Cramer's rule, we can write the entries of $M=K_{\perp}K^{-1}\det K$ as 
\begin{equation*}
   M_{ji} = e_{j}^{\Ttran}Me_{i} = (K_{\perp}^{\Ttran}e_{j})^{\Ttran}K^{-1}e_{i}\cdot\det K = \det K^{(i\leftarrow j)},\quad 1\leq i\leq m,\;1\leq j\leq n-m.
\end{equation*}
Note that $K^{(i\leftarrow j)}\Pi$ has the same Vandermonde-like structure as $K\Pi$. This will allow us to reuse some arguments from \cref{sec:negmoments}.

We first state the second-moment estimate needed in the proof of \cref{thm:M-high-moment}.
\begin{lemma} \label{thm:row-replacement-second-moment}
Suppose that $\gapb>0$.
For \(1\le i\le m\) and \(1\le j\le n-m\),
    \begin{equation}
        \mathbb E|\det K^{(i\leftarrow j)}|^2 \leq \chi_{b,d}\,(\gapb)^{-2(d-1)} \mathbb E|\det K|^2.
        \label{eq:row-replacement-second-moment}
    \end{equation}
\end{lemma}
\begin{proof}[Proof of \cref{thm:M-high-moment}]
Equation~\cref{eq:innerprod} with $K$ replaced by 
$K^{(i\leftarrow j)}$ shows that 
$\det(K^{(i\leftarrow j)} \Pi)$ can be expressed as 
the inner product of a deterministic vector with
the tensor product
\[
 z_1 \otimes \cdots \otimes  z_{i-1} \otimes  z_{m+j} \otimes  z_{i+1} \otimes \cdots \otimes z_m
\]
of \(m\) independent Gaussian random vectors.
Applying \Cref{lemma:moments} first with \(s=2\)
and then with \(s=p\) thus gives
\[
  \bigl(\mathbb E|M_{ji}|^p\bigr)^{1/p}
  \le \mu_p^{m/p}\bigl(\mathbb E|M_{ji}|^2\bigr)^{1/2}.
\]
Since \(p\ge2\),
Minkowski's inequality in $L^{p/2}$ gives
\[
 \bigl(\mathbb E\|M\|_{\mathrm F}^{p}\bigr)^{2/p}
 =\bigg\|\sum_{j,i}|M_{ji}|^2\bigg\|_{L^{p/2}}
 \le \sum_{j,i}\bigl(\mathbb E|M_{ji}|^p\bigr)^{2/p}
 \le \mu_p^{2m/p}\sum_{j,i}\mathbb E|M_{ji}|^2 .
\]
Applying \Cref{thm:row-replacement-second-moment} to the \(m(n-m)\) terms $M_{ji} =  \det K^{(i\leftarrow j)}$ proves the theorem.
\end{proof}

The rest of this subsection is concerned with proving \cref{thm:row-replacement-second-moment} by a combinatorial argument. To this end, we fix $1\leq i\leq m$ and $1\leq j\leq n-m$. We may assume $\lambda_{m+j}>\lambda_m$ without loss of generality; otherwise we replace $A$ by $-A$ and adjust the enumeration of eigenvalues accordingly.
Then the definition of $\gapb$ gives
\begin{equation}
    \label{eq:gap-tail}
    \lambda_{k+b}-\lambda_k\geq\gapb\,(\lambda_{m+j}-\lambda_k),\qquad 1\leq k\leq m-b.
\end{equation}

To prove \cref{thm:row-replacement-second-moment}, we first rewrite the second moments of $\det K$ and $\det K^{(i\leftarrow j)}$ as sums over balanced colorings. For each $\phi\in\Phi_{\mathsf{bal}}$, 
let $\Delta_{\phi}^{(i\leftarrow j)}$ denote  $\Delta_\phi$ with $\lambda_i$ replaced by $\lambda_{m+j}$ and all other eigenvalues held fixed.
As before, we let $z_i\in\R^b$ denote the
transpose of the $i$th row of $\Omega$, which is a standard Gaussian random vector.
The determinant expansion~\eqref{eq:innerprod}
for $K^{(i\leftarrow j)}\Pi$ is obtained by replacing
$\lambda_i$ with $\lambda_{m+j}$ in the coefficients
$\Delta_\phi$ and $z_i$ with $z_{m+j}$ in the random
tensor. \cref{lemma:detphik} and the second-moment calculation in the proof
of \cref{cor:var} then give
\[
  \mathbb E\abs{\det K}^2
  = \sum_{\phi\in\Phi_{\mathsf{bal}}} \Delta_\phi^2 
  \quad\text{and}\quad 
  \mathbb E\abs{\det K^{(i\leftarrow j)}}^2
  = \sum_{\phi\in\Phi_{\mathsf{bal}}} (\Delta_{\phi}^{(i\leftarrow j)})^2.
\]

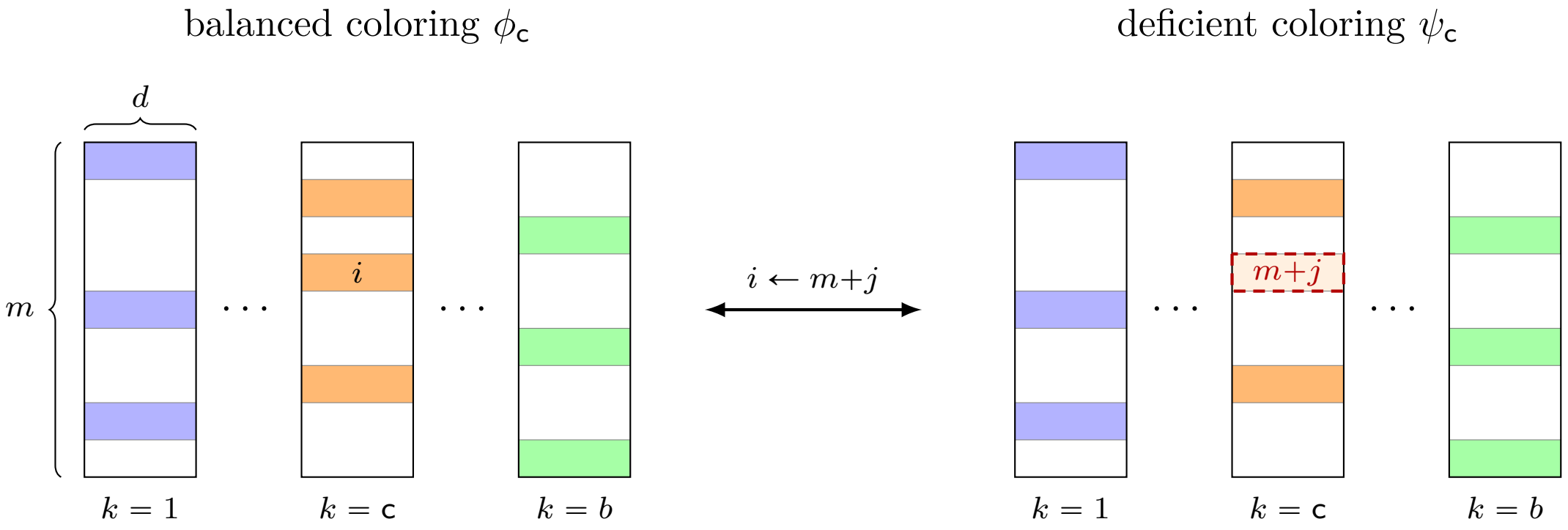
\begin{figure}[htbp]
  \centering
  \newcommand{\colblock}[2]{
    \draw (#1,0) rectangle ++(0.72,-2.16);
    \node[font=\scriptsize, below] at (#1+0.36,-2.19) {#2};}
  \newcommand{\selrow}[3]{
    \filldraw[#3, draw=black!50, very thin] (#1,-0.24*#2+0.24) rectangle ++(0.72,-0.24);}
  \begin{tikzpicture}[scale=1.4,
      c1/.style={fill=blue!30},
      c2/.style={fill=orange!55},
      c3/.style={fill=green!35},
      miss/.style={fill=orange!12}]
    \begin{scope}
      \node[font=\small] at (1.76,0.75) {balanced coloring $\phi_{\c}$};
      \selrow{0}{1}{c1} \selrow{0}{5}{c1} \selrow{0}{8}{c1}
      \selrow{1.4}{2}{c2} \selrow{1.4}{4}{c2} \selrow{1.4}{7}{c2}
      \selrow{2.8}{3}{c3} \selrow{2.8}{6}{c3} \selrow{2.8}{9}{c3}
      \colblock{0}{$k=1$}
      \node at (1.06,-1.08) {$\cdots$};
      \colblock{1.4}{$k=\c$}
      \node[font=\scriptsize, inner sep=0pt] at (1.76,-0.84) {$i$};
      \node at (2.46,-1.08) {$\cdots$};
      \colblock{2.8}{$k=b$}
      \draw[decorate, decoration={brace, amplitude=3pt}]
        (0,0.08) -- (0.72,0.08) node[midway, above=2pt, font=\scriptsize] {$d$};
      \draw[decorate, decoration={brace, amplitude=3pt, mirror}]
        (-0.15,0) -- (-0.15,-2.16) node[midway, left=3pt, font=\scriptsize] {$m$};
    \end{scope}
    \draw[latex-latex, thick] (4.0,-1.08) -- node[above, font=\scriptsize] {$i\leftarrow m{+}j$} (5.4,-1.08);
    \begin{scope}[xshift=6cm]
      \node[font=\small] at (1.76,0.75) {deficient coloring $\psi_{\c}$};
      \selrow{0}{1}{c1} \selrow{0}{5}{c1} \selrow{0}{8}{c1}
      \selrow{1.4}{2}{c2} \selrow{1.4}{4}{miss} \selrow{1.4}{7}{c2}
      \selrow{2.8}{3}{c3} \selrow{2.8}{6}{c3} \selrow{2.8}{9}{c3}
      \colblock{0}{$k=1$}
      \node at (1.06,-1.08) {$\cdots$};
      \colblock{1.4}{$k=\c$}
      \draw[red!70!black, densely dashed, thick] (1.4,-0.72) rectangle ++(0.72,-0.24);
      \node[font=\scriptsize, inner sep=0pt, red!70!black] at (1.76,-0.84) {$m{+}j$};
      \node at (2.46,-1.08) {$\cdots$};
      \colblock{2.8}{$k=b$}
    \end{scope}
  \end{tikzpicture}
  \caption{Illustration of a balanced coloring and its
corresponding deficient coloring obtained by removing
row $i$.}
  \label{fig:deficient-coloring}
\end{figure}

To relate the coefficients $\Delta_\phi$ and
$\Delta_\phi^{(i\leftarrow j)}$, it is convenient to
consider the coloring obtained by removing row $i$.
A \emph{deficient coloring} with deficient color $\c$
is a map
\begin{equation*}
    \psi_{\c}:\{1,\dots,m\}\setminus\{i\}\longrightarrow\{1,\dots,b\},
\end{equation*}
in which the color $\c$ is used $d-1$ times and every other color is used $d$ times; see \cref{fig:deficient-coloring}. Restricting a balanced coloring $\phi_{\c}$ with $\phi_{\c}(i)=\c$ to $\{1,\dots,m\}\setminus\{i\}$ gives a bijection 
\begin{equation}
    \label{eq:correspondence}
    \phi_{\c}\leftrightarrow\psi_{\c}
\end{equation}
between balanced and deficient colorings; we use this correspondence throughout.

Let 
\begin{equation*}
    S_{\psi_{\c},k}\defi\psi_{\c}^{-1}(k)\subset\{1,\dots,m\}\setminus\{i\}
    \quad\text{and}\quad
    \Delta_{\psi_{\c}}\defi\prod_{k=1}^b\Delta(S_{\psi_{\c},k}).
\end{equation*}
For a balanced coloring $\phi_{\c}$ and its corresponding deficient coloring $\psi_{\c}$, we have:
\begin{equation*}
    S_{\phi_{\c},\c}=S_{\psi_{\c},\c}\cup\{i\}
    \quad\text{and}\quad 
    S_{\phi_{\c},\c'}=S_{\psi_{\c},\c'}\quad\text{for all}\quad \c'\neq\c.
\end{equation*}
The following lemma gives expansions of the second moments in terms of these colorings.
\begin{lemma}
    \label{lem:deficient-coloring-expansions}
    Under the correspondence \cref{eq:correspondence}, we have
    \begin{align}
        \mathbb{E}\bigl(\abs{\det K}^2\bigr) & =\sum_{\phi_{\c}\in\Phi_{\mathsf{bal}}}\Delta_{\psi_{\c}}^2 \prod_{k\in S_{\psi_{\c},\c}}|\lambda_i-\lambda_k|^2, \label{eq:deficient-det-K}                            \\
        \mathbb{E}\bigl(\abs{\det K^{(i\leftarrow j)}}^2\bigr) & =\sum_{\phi_{\c}\in\Phi_{\mathsf{bal}}}\Delta_{\psi_{\c}}^2 \prod_{k\in S_{\psi_{\c},\c}}|\lambda_{m+j}-\lambda_k|^2.
        \label{eq:deficient-det-K-replaced}
    \end{align}
\end{lemma}
\begin{proof}
    Separating from $\Delta(S_{\phi_{\c},\c})$ the factors involving $\lambda_i$ gives
    \begin{equation*}
        \Delta_{\phi_{\c}}^2
        =\Delta_{\psi_{\c}}^2
        \prod_{k\in S_{\psi_{\c},\c}}
        |\lambda_i-\lambda_k|^2.
    \end{equation*}
    Summing this identity over $\phi_{\c}\in\Phi_{\mathsf{bal}}$ and using the
    second-moment formula for $\det K$ gives
    \cref{eq:deficient-det-K}.
    For $K^{(i\leftarrow j)}$, the deficient color class
is instead completed by the index $m+j$.
Since
\[
    \Delta(S_{\psi_{\c},\c}\cup\{m+j\})^2
    =
    \Delta(S_{\psi_{\c},\c})^2
    \prod_{k\in S_{\psi_{\c},\c}}
    |\lambda_{m+j}-\lambda_k|^2,
\]
we obtain
    \begin{equation*}
        \bigl(\Delta_{\phi_{\c}}^{(i\leftarrow j)}\bigr)^2
        =\Delta_{\psi_{\c}}^2
        \prod_{k\in S_{\psi_{\c},\c}}
        |\lambda_{m+j}-\lambda_k|^2.
    \end{equation*}
    Summing over $\Phi_{\mathsf{bal}}$ and using the second-moment formula for the
    row-replaced determinant gives \cref{eq:deficient-det-K-replaced}.
\end{proof}

With \cref{lem:deficient-coloring-expansions}, we can immediately prove \cref{thm:row-replacement-second-moment} for $b=1$.

\begin{proof}[Proof of \cref{thm:row-replacement-second-moment} for $b=1$] 
    In this case, $m=d$. By definition, $\Phi_{\mathsf{bal}}=\{\phi_1\}$, and its corresponding deficient coloring $\psi_1$ satisfies $S_{\psi_1,1}=\{1,\dots,m\}\setminus\{i\}$. The same factor $\Delta_{\psi_1}^2$ appears in \cref{eq:deficient-det-K,eq:deficient-det-K-replaced}.
    For any $k\in S_{\psi_1,1}$, setting $r=\min\{i,k\}$
and using \cref{eq:gap-tail} gives
\begin{equation*}
    \gapb\cdot|\lambda_{m+j}-\lambda_k|
    \leq \gapb(\lambda_{m+j}-\lambda_r)
    \leq \lambda_{r+1}-\lambda_r
    \leq |\lambda_i-\lambda_k|.
\end{equation*}
    The proof is completed by comparing the two products in \cref{eq:deficient-det-K,eq:deficient-det-K-replaced}.
\end{proof}

In the following, we consider the challenging case $b\geq2$. 
Define the near set of indices associated with $\lambda_i$ by
\begin{equation*}
    \mathcal C\defi\Bigl\{k\in\{1,\dots,m\}\setminus\{i\}:
    \frac{|\lambda_i-\lambda_k|}{\lambda_{m+j}-\lambda_k}<\frac{\gapb}{2}\Bigr\}.
\end{equation*}
By \cref{eq:gap-tail}, we have $\abs{\mathcal C}\leq b-1$.
For an integer $h\geq 0$, let $\Phi_{h}\subseteq\Phi_{\mathsf{bal}}$ consist of
the balanced colorings whose corresponding deficient coloring has a deficient color class that contains exactly $h$
indices from the near set $\mathcal C$:
\begin{equation*}
    \Phi_{h}\defi\{\phi_{\c}\in\Phi_{\mathsf{bal}}:
    |S_{\psi_{\c},\c}\cap\mathcal C|=h\}.
\end{equation*}
Then $\Phi_{\mathsf{bal}}$ is the disjoint union of the sets $\Phi_{h}$ for $0\leq h\leq \min\{b-1,d-1\}$.
For each $h$, we define
\begin{equation*}
    \Delta_h\defi\sum_{\phi_{\c}\in\Phi_{h}}
    \Delta_{\psi_{\c}}^2\prod_{k\in S_{\psi_{\c},\c}}|\lambda_{m+j}-\lambda_k|^2.
\end{equation*}
The two determinant moments can now be bounded directly in terms of these quantities.
\begin{lemma}
    \label{lem:moment-bounds-deficient-colorings} 
    Suppose that $b\geq2$ and $\gapb>0$. With $\Delta_h$ defined above, we have
    \begin{equation*}
        \mathbb{E}\bigl(\abs{\det K}^2\bigr)
        \geq(\gapb/2)^{2(d-1)}\Delta_0
        \quad\text{and}\quad
        \mathbb{E}\bigl(\abs{\det K^{(i\leftarrow j)}}^2\bigr)
        =\sum_{h=0}^{\min\{b-1,d-1\}}\Delta_h.
    \end{equation*}
\end{lemma}
\begin{proof}
   The second claim is \cref{eq:deficient-det-K-replaced}, because the sets $\Phi_{h}$ partition $\Phi_{\mathsf{bal}}$.
    For the first claim, since every summand in \cref{eq:deficient-det-K} is nonnegative, we 
    bound the sum by restricting it to $\Phi_{0}$:
    \begin{equation*}
        \begin{aligned}
        \mathbb{E}\bigl(\abs{\det K}^2\bigr)
        &\geq\sum_{\phi_{\c}\in\Phi_{0}}\Delta_{\psi_{\c}}^2
        \prod_{k\in S_{\psi_{\c},\c}}|\lambda_i-\lambda_k|^2\\ 
        &\geq \bigl(\frac{\gapb}{2}\bigr)^{2(d-1)}
        \sum_{\phi_{\c}\in\Phi_{0}}\Delta_{\psi_{\c}}^2\prod_{k\in S_{\psi_{\c},\c}}|\lambda_{m+j}-\lambda_k|^2
        = \bigl(\frac{\gapb}{2}\bigr)^{2(d-1)}\Delta_{0}.
        \end{aligned}
    \end{equation*}
    Here, we used $|\lambda_i-\lambda_k|\geq(\gapb/2)\cdot\abs{\lambda_{m+j}-\lambda_k}$ in the second inequality.
\end{proof}

To use the bounds of \Cref{lem:moment-bounds-deficient-colorings}, it remains to compare $\Delta_h$ with $\Delta_0$.

\begin{lemma}
    \label{lem:deficient-coloring-recursion}
    Suppose that $b\geq2$ and $\gapb>0$. Then
    \begin{equation}
        \Delta_h\leq(b-1)\binom{d}{h}\binom{d-1}{h}\,\Delta_{0}
        \quad\text{for}\quad 0\leq h\leq\min\{b-1,d-1\}.
        \label{eq:Delta-h-recursion}
    \end{equation}
\end{lemma}
\begin{proof}
The case $h=0$ is trivial. We consider a fixed $1\leq h\leq\min\{b-1,d-1\}$ and a fixed coloring $\phi_{\c}\in\Phi_{h}$. Let 
\begin{equation*}
    \mathcal N\defi S_{\psi_{\c},\c}\cap\mathcal C.
\end{equation*}
be the set of indices in the deficient color class
that belong to $\mathcal C$ (corresponding to eigenvalues near $\lambda_i$).
By definition of $\Phi_{h}$, $\abs{\mathcal N}=h$.
    Since $\abs{\mathcal C}\leq b-1$, we know that at most $b-1-h$ indices of $\mathcal C$ lie outside $S_{\psi_{\c},\c}$, so at least $h\geq 1$ of the $b-1$ non-deficient color classes are disjoint from $\mathcal C$.
    Let $\widetilde{\c}$ be the smallest such color.
    
    Our aim is to remove all indices in $\mathcal N$
from the deficient color class by exchanging their
colors with those of $h$ indices outside $\mathcal C$.
To this end, we consider all $\binom{d}{h}$ subsets
$\mathcal F\subseteq S_{\psi_{\c},\widetilde{\c}}$
of cardinality $h$.
For each such $\mathcal F$, let $\phi_{\c}^{\mathcal N\leftrightarrow \mathcal F}\in\Phi_{\mathsf{bal}}$ be the balanced coloring obtained from $\phi_{\c}$ by exchanging the colors of the indices in $\mathcal N$ and $\mathcal F$, and let $\psi_{\c}^{\mathcal N\leftrightarrow \mathcal F}$ be its corresponding deficient coloring, i.e.,
    \begin{equation*}
        S_{\psi_{\c}^{\mathcal N\leftrightarrow \mathcal F},\c}=(S_{\psi_{\c},\c}\setminus \mathcal N)\cup \mathcal F,\quad
        S_{\psi_{\c}^{\mathcal N\leftrightarrow \mathcal F},\widetilde{\c}}=(S_{\psi_{\c},\widetilde{\c}}\setminus \mathcal F)\cup \mathcal N,\quad
        S_{\psi_{\c}^{\mathcal N\leftrightarrow \mathcal F},k'}=S_{\psi_{\c},k'}\ \text{ for } k'\neq\c,\widetilde{\c}.
    \end{equation*}
    Since $\mathcal N\subseteq\mathcal C$ and $\mathcal F\cap\mathcal C=\emptyset$, we have $\phi_{\c}^{\mathcal N\leftrightarrow \mathcal F}\in\Phi_{0}$.

    Applying Sylvester's identity \cite[Chap.~8, Lem.~2]{Fulton1997}
to the Vandermonde determinants
$\Delta(S_{\psi_{\c},\c}\cup\{m+j\})$ and
$\Delta(S_{\psi_{\c},\widetilde{\c}})$,
we exchange the fixed set of indices $\mathcal N$ with
all possible sets $\mathcal F$ of cardinality $h$
in the second determinant.
Taking into account that all other color classes remain
unchanged, we obtain
\begin{equation*}
    \Delta_{\phi_{\c}}^{(i\leftarrow j)}
    =
    \sum_{\substack{\mathcal F\subseteq S_{\psi_{\c},\widetilde{\c}}\\
                    \abs{\mathcal F}=h}}
    \pm\Delta_{\phi_{\c}^{\mathcal N\leftrightarrow\mathcal F}}
    ^{(i\leftarrow j)}.
\end{equation*}
Applying the Cauchy--Schwarz inequality yields
\begin{equation}
    \label{eq:Delta-h-inequality}
    \bigl(\Delta_{\phi_{\c}}^{(i\leftarrow j)}\bigr)^2
    \leq \binom{d}{h}
    \sum_{\substack{\mathcal F\subseteq S_{\psi_{\c},\widetilde{\c}}\\
                    \abs{\mathcal F}=h}}
    \bigl(\Delta_{\phi_{\c}^{\mathcal N\leftrightarrow\mathcal F}}
    ^{(i\leftarrow j)}\bigr)^2.
\end{equation}
Recall from the definition of $\Delta_h$ and the proof of
\cref{lem:deficient-coloring-expansions} that
\[
    \Delta_h =
    \sum_{\phi_{\c}\in\Phi_h}
    \bigl(\Delta_{\phi_{\c}}^{(i\leftarrow j)}\bigr)^2.
\]
Since $\phi_{\c}\in\Phi_h$ and
$\phi_{\c}^{\mathcal N\leftrightarrow\mathcal F}\in\Phi_0$,
the left-hand side of \cref{eq:Delta-h-inequality} is a
summand of $\Delta_h$, whereas the sum on the right-hand
side consists of summands of $\Delta_0$.

We claim that each $\phi_{\c}'\in\Phi_0$ can arise
from at most $(b-1)\binom{d-1}{h}$ pairs
$(\phi_{\c},\mathcal F)$ in the above construction.
Indeed, given $\phi_{\c}'$, the original coloring
$\phi_{\c}$ is uniquely determined by the choice of
$\widetilde{\c}$ and $\mathcal F$:
since the original color class
$S_{\psi_{\c},\widetilde{\c}}$ was disjoint from
$\mathcal C$, we can recover
\[
    \mathcal N=S_{\psi_{\c}',\widetilde{\c}}\cap\mathcal C
\]
and reverse the exchange of colors.
There are at most $b-1$ choices of $\widetilde{\c}$
and $\binom{d-1}{h}$ choices of
$\mathcal F\subseteq S_{\psi_{\c}',\c}$.
Consequently, summing \cref{eq:Delta-h-inequality}
over $\phi_{\c}\in\Phi_h$ gives
\[
    \Delta_h\leq
    (b-1)\binom{d}{h}\binom{d-1}{h}\Delta_0,
\]
which completes the proof.
\end{proof}

\begin{proof}[Proof of \cref{thm:row-replacement-second-moment} for $b\geq2$]
    Combining \cref{eq:Delta-h-recursion} with
    \cref{lem:moment-bounds-deficient-colorings}, we finish the proof:
    \begin{align*}
        \mathbb{E}\bigl(\abs{\det K^{(i\leftarrow j)}}^2\bigr) & =\sum_{h=0}^{\min\{b-1,d-1\}}\Delta_h \leq\sum_{h=0}^{\min\{b-1,d-1\}} (b-1)\binom{d}{h}\binom{d-1}{h}\Delta_0         \\
         & \leq\chi_{b,d}\,(\gapb)^{-2(d-1)} \mathbb{E}\bigl(\abs{\det K}^2\bigr).
    \end{align*}\end{proof}

\section*{AI Statement}

During the preparation of this work, the authors used ChatGPT 5.6 Sol to generate the initial mathematical logic and draft for the proof of the main result. After using this tool, the authors compltely rewrote the proof and independently verified its mathematical correctness. The authors take full responsibility for the final content, accuracy, and integrity of the published work.

\appendix

\section{Moments of Gaussian tensor products}

\begin{lemma} \label{lemma:moments}
let $\omega=g_1\otimes\cdots\otimes g_m$ for independent Gaussian random vectors $g_1,\ldots,g_m$
and consider a nonzero deterministic vector $u$
of the same length. Then, for $s\in(-1,0)\cup[2,\infty)$,
\[
 \mathbb E\abs{\ip{u}{\omega}}^s\le\mu_s^m\norm{u}^s,\qquad
 \mu_s:=\mathbb E\abs{\gamma}^s,  \quad \gamma\sim \mathcal N(0,1).
\]
For $s= 2$, this inequality becomes an equality with $\mu_2 = 1$.
\end{lemma}

\begin{proof}
The result is proven by induction over $m$.
For $m=1$, the scalar product has the distribution of $\norm{u}\gamma$.
For the induction step, put $\omega'=g_1\otimes\cdots\otimes g_{m-1}$,
and write $u=\sum_j u_j\otimes e_j$, with the $j$th unit vector $e_j$, such that
\[
 \ip{u}{\omega} = \sum_j X_j \cdot \ip{e_j}{g_m}, \quad \text{with} \quad X_j:=\ip{u_j}{\omega'}, \quad  \ip{e_j}{g_m} \stackrel{\mathrm{iid}}{\sim} \mathcal N(0,1).
\]
It follows that, conditionally on $\omega'$,
$\ip{u}{\omega}$ is a centered normal random variable with variance
$\sum_j X_j^2$.

Set $\alpha_j:=\norm{u_j}^2/\norm{u}^2$, omitting indices for which
$u_j=0$. Then $\sum_j \alpha_j=1$.
Using the conditional Gaussian distribution above,
the convexity of $t\mapsto t^{s/2}$, and the induction hypothesis,
we obtain
\begin{align*}
 \frac{\mathbb E\abs{\ip{u}{\omega}}^s}{\norm{u}^s}
 & =\mu_s\,\mathbb E\Big(\sum_j \frac{X_j^2}{\norm{u}^2}\Big)^{s/2}
 =\mu_s\,\mathbb E\Big(\sum_j \alpha_j \,\frac{X_j^2}{\norm{u_j}^2}\Big)^{s/2} \\
 &\le \mu_s\sum_j \alpha_j \,\frac{\mathbb E\abs{X_j}^s}{\norm{u_j}^s}
 \le \mu_s\sum_j \alpha_j \mu_s^{m-1} =\mu_s^m.
\end{align*}
For $s=2$, these inequalities become equalities.
\end{proof}

\color{black}

\end{document}